\documentclass[a4paper,11pt]{amsart}
\usepackage[utf8]{inputenc}

\usepackage[hidelinks]{hyperref}
\usepackage{mathrsfs, amssymb, amsfonts}
\usepackage{url}

  \newcommand{\pa}{\mathrm{PA}}

  \newcommand{\T}{\mathrm{T}}
  \newcommand{\s}{\mathrm{S}}
  \newcommand{\U}{\mathrm{U}}
  
  \newcommand{\W}{W}

\newenvironment{intproof}
  {\par\normalfont
   \trivlist
   \item[\hskip\labelsep\itshape Proof.]\ignorespaces}
  {\endtrivlist}

\newcommand{\con}{\mathrm{Con}}
\newcommand{\tr}{\mathrm{Tr}}
\newcommand{\prf}{\mathrm{Prf}}
\newcommand{\pr}{\mathrm{Pr}}

\newcommand{\Th}{\mathrm{Th}}

\newcommand{\IS}{\mathrm{I}\Sigma_1}
\newcommand{\ISnp}{\mathrm{I}\Sigma_{n+1}}

\theoremstyle{definition}
\newtheorem{thm}{Theorem}[section]
\newtheorem{fact}{Fact}
\newtheorem{alpthm}{Theorem}

\newtheorem{cor}[thm]{Corollary}
\newtheorem*{defn*}{Definitions}
\newtheorem*{quest*}{Question}
\newtheorem{claim}{Claim}

\theoremstyle{definition}
\newtheorem{rem}[thm]{Remark}

\makeatletter
\newcounter{parentfact}
\newenvironment{subfacts}{%
  \refstepcounter{fact}
  \protected@edef\theparentfact{\thefact}%
  \setcounter{parentfact}{\value{fact}}%
  \setcounter{fact}{0}%
  \def\thefact{\theparentfact\alph{fact}}
  \ignorespaces
}{%
  \setcounter{fact}{\value{parentfact}}
  \ignorespacesafterend
}
\makeatother

\title[Solution of a problem of Ali Enayat]{Solution of a problem of Ali Enayat:\\
  Probing the limits of flexibility}

\author{Rasmus Blanck}

\address{Department of Philosophy, Linguistics and Theory of Science,
University of Gothenburg, Box 200, SE-405 30 G\"oteborg, Sweden}
\email{rasmus.blanck@gu.se}
\date{\today}

\begin{document}
\begin{abstract}
We answer in the negative a question posed by Ali Enayat concerning a simultaneous
generalisation of Gödel's incompleteness theorems, Kripke's theorem on flexible
formulae, and Woodin's theorem on the universal algorithm, while identifying a
natural condition under which a positive answer is possible.
Theorem A establishes such a partial positive answer by strengthening
Woodin's theorem to allow arbitrary
$\Sigma_1$
formulae as targets, provided that the flexible
formula defines a finite set in the initial model. Theorem B shows that this
qualification is essential: without it, the proposed generalisation is impossible.
\end{abstract}

  \maketitle

\section{Introduction}
\label{sect:intro}

Gödel's incompleteness theorems \cite{godel1931} have been strengthened along
several axes.
One direction concerns internalising their proofs, as in Feferman's theorem
\cite{feferman1960} showing that $\T + \lnot \con_\T$ is interpretable in
$\T$, while $\T + \con_\T$ is not.
Another seeks to construct formulas exhibiting
stronger independence properties, such as Mostowski's independent formulas
\cite{mostowski1961} with no provable non-trivial propositional combinations,
or Kripke's flexible formulas \cite{kripke1962} that can consistently agree with
any other formula of the same complexity.

A much later generalisation is Woodin's theorem \cite{woodin2011}, which was
subsequently extended in the author's joint work with Enayat \cite{blanck_enayat2017},
where it was also related to Kripke's theorem on flexible formulae. This result was
later popularised as ``the universal algorithm'' by Joel David Hamkins
\cite{hamkins2016},
implicitly generalising the incompleteness theorems along both of these axes.
When travelling from Tehran to Frankfurt in early August 1991, on their way from
The First Iranian Summer School in Logic, Hugh Woodin recounted the
result to Ali Enayat:

\begin{thm}[Woodin \cite{woodin2011}]
\label{thm:W}
  Let $\T$ be a consistent, r.e.\ extension of $\pa$ in the same language.
  There is an $e \in \omega$ such that, when understood as a code for a
  Turing machine program, it satisfies the following three conditions:
  \begin{enumerate}
    \item $\pa$ proves ``the output of $e$ is a finite binary sequence'';
    \item $\pa$ proves ``the output of $e$ is empty iff $\con_{\T}$ holds'';
    \item If $\mathcal{M}$ is a countable model of $\T$ and $t$ is an
    $\mathcal{M}$-finite binary sequence properly extending the output of $e$ in
    $\mathcal{M}$,
    then $\mathcal{M}$ has an end-extension
    satisfying $\T$ plus ``the output of $e$ is precisely $t$''.
  \end{enumerate}
\end{thm}
\noindent Woodin mentioned Kleene's second recursion theorem \cite{kleene1938},
and Friedman's self-embedding theorem \cite{friedman1973} as two key proof
ingredients, but gave no further details.\footnote{Modern expositions of these
proof ingredients are due to Moschovakis \cite{moschovakis2010} and Kaye
\cite{kaye1991}, respectively, with further refinements of Friedman's theorem
by Bahrami and Enayat \cite{bahrami_enayat2018}.}
The proof eventually appeared in the 2011 volume \emph{Infinity: New research frontiers}
\cite{heller_woodin2011}, which renewed Enayat's interest in the result.

Intensive email discussions between Enayat, Volodya Shavrukov and Albert Visser
in early 2012 showed that the use of Friedman's embedding theorem can be
replaced with the arithmetised completeness theorem, with the consequence that the
countability condition on the model $\mathcal{M}$ of Woodin's theorem can be removed.
Moreover, this results yields, via the
 Orey--Hájek--Guaspari--Lindström characterisation,
the \emph{interpretability} of
$\T$ + ``the output of $e$ is $t$'' in $\T$ + ``the output of $e$ is an
initial substring of $t$''
when $t$ is a new constant symbol that is kept fixed in the translation; a variation
of Feferman's result on the interpretability of inconsistency \cite{feferman1960}.

The Enayat--Shavrukov--Visser email exchange further uncovered a relation to
Kripke's theorem on the existence of flexible formulas:

\begin{thm}[Kripke \cite{kripke1962}]
\label{thm:K}
There is a $\Sigma_{n+1}$ formula $\gamma(x)$ such that for all
$\sigma(x) \in \Sigma_{n+1}$,
the theory
$\T \mathrel{+} \forall x( \gamma(x) \leftrightarrow \sigma(x))$
is consistent. Such a formula is \emph{$\Sigma_{n+1}$-flexible} for
$\Sigma_{n+1}$ over $\T$.
\end{thm}

When coupled with the completeness theorem, Kripke's result gives rise to
end-extensions of the standard model $\mathbb{N}$ satisfying
$\T \mathrel{+} \forall x (\gamma(x) \leftrightarrow \sigma(x))$,
and by applying the arithmetised completeness theorem such end-extensions can be
constructed for any model of $\pa + \con_\T$.\footnote{See also Theorem \ref{thm:B}
in Appendix A.} These results are stronger than Woodin's in that they allow
infinite extensions of $\gamma$ and $\sigma$, but weaker since they only apply
to models of $\con_\T$.

While Woodin's theorem is framed in semantic terms, concerning the binary-sequence
output of Turing machines in models and their end extensions, Kripke's theorem is
instead formulated using syntactic notions. Enayat proposed switching the output format
of Woodin's theorem to finite sets to facilitate the comparison of the two theorems.
Further utilising an effective correspondence between r.e.\ sets, Turing machine
programs, and $\Sigma_1$ formulas, we opt for a syntactic formulation of Woodin's
theorem where both the algorithm and its output are expressed by $\Sigma_1$ formulas.

For $\Sigma_1$ formulas $\gamma(x)$ and $\sigma(x)$ we use
$\gamma \mathop{\subseteq} \sigma$, $\gamma \mathop{\equiv} \sigma$ and
$\gamma \mathop{\equiv} \bot$ as shorthand for
$\forall x (\gamma(x) \rightarrow \sigma(x))$,
$\forall x (\gamma(x) \leftrightarrow \sigma(x))$ and
$\forall x \lnot \gamma(x)$, respectively.
For terms $s$, the expression $\gamma \mathrel{\equiv} s$ is short for
$\forall x (\gamma (x) \leftrightarrow x E s)$ where $E$ is Ackermann's membership
relation, and $\exists t (\gamma \mathrel{\equiv} t)$ can be understood as both
``$\gamma$ is bounded'' and ``$\gamma$ is finite''. With this new notation,
Woodin's theorem can be stated as:

\begin{thm}[Woodin, syntactic version]
  There is a $\Sigma_{1}$ formula $\gamma(x)$ such that
  $\pa \mathrel{+} \con_\T \vdash \gamma \mathop{\equiv} \bot$,
$\T \vdash \exists t (\gamma \mathrel{\equiv} t)$,
  and for all
  $\sigma(x) \in \Sigma_1$,
  \begin{itemize}
\item[] every countable model
of $\T \mathrel{+} \gamma \mathop{\subseteq} \sigma \mathrel{+} \sigma \mathop{\equiv} s$
    end-extends to a model
    of $\T \mathrel{+} \gamma \mathop{\equiv} s$,
\end{itemize}
where $s$ is a new constant symbol.
\end{thm}

Against the background of Woodin's and Kripke's theorems, Enayat asked whether the two
results could be combined as to generalise Woodin's theorem to infinite extensions
of $\sigma$:

\begin{quest*}[Ali Enayat; see also \cite{blanck2017,blanck2021,blanck_enayat2017}]
Is there a $\Sigma_1$ formula $\gamma(x)$ such that
$\pa \mathrel{+} \con_\T \vdash \gamma \mathop{\equiv} \bot$, and for each
$\sigma(x) \in \Sigma_1$, we have that
\begin{itemize}
\item[] every model of $\T \mathrel{+} \gamma \mathop{\subseteq} \sigma$ end-extends
to a model of $\T \mathrel{+} \gamma \mathop{\equiv} \sigma $?
\end{itemize}
\end{quest*}
\noindent To exclude the trivial positive answer
$\gamma(x) := \lnot \con_\T \land x = x$ which is available precisely for theories
$\T$ such that $\T \vdash \lnot \con_\T$, we henceforth assume that $\T$ is such that
$\T + \con_\T$ is consistent.\footnote{See also Remark~7.15 of
Blanck \cite{blanck2017}.}

The two main results of this note show that Woodin's theorem can indeed be further
strengthened, but that Enayat's question has a negative answer in general.

\setcounter{alpthm}{0}
\begin{alpthm}\label{thm:volodya}
There is a $\Sigma_1$ formula $\gamma(x)$ such that
$\pa \mathrel{+} \con_\T \vdash \gamma \mathop{\equiv} \bot$, and
for all $\sigma(x) \in \Sigma_1$,
\begin{itemize}
\item[] every model of $\T \mathrel{+} \gamma \mathop{\subseteq} \sigma \mathrel{+}
\exists t (\gamma \mathrel{\equiv} t)$
end-extends to a model of $\T \mathrel{+} \gamma \mathop{\equiv} \sigma$.\footnote{The
statement of Theorem \ref{thm:volodya} and a proof idea were found in conversation
with ChatGPT. See the AI declaration for details.}
\end{itemize}
\end{alpthm}

\begin{alpthm}
\label{thm:counterexample}
For every $\Sigma_1$-flexible formula $\gamma(x) \in \Sigma_1$,
we can effectively construct
a $\sigma(x) \in \Sigma_1$ for which there is a countable model of
$\T \mathrel{+} \gamma \mathop{\subseteq} \sigma$
with no extension to a model
of $\T \mathrel{+} \gamma \mathop{\equiv} \sigma$.\footnote{The
counterexample constructed in the proof of Theorem~\ref{thm:counterexample} was
found in conversation with ChatGPT. See the AI declaration for details.}
\end{alpthm}

\setcounter{alpthm}{0}

The rest of this note is organised as follows.
Section~\ref{sect:prelim} presents some telegraphic preliminaries.
Section~ \ref{sect:positive} proves the partial positive result
Theorem~\ref{thm:volodya}, while Section~\ref{sect:negative} proves the
negative result Theorem~\ref{thm:counterexample}. The final
Section~\ref{sect:generalisations} briefly discusses further generalisations.

\section{Preliminaries}
\label{sect:prelim}
The preliminaries are kept to a minimum, for a reasonable amount of self-containedness.
For further context and any background material missing from here, the reader is
referred to the books by Hájek and Pudlák \cite{hajek_pudlak1993},
Kaye \cite{kaye1991}, Lindström \cite{lindstrom2003}, and Rogers \cite{rogers1967}.

\begin{defn*}
\leavevmode
\begin{itemize}
\item Let $\Delta_0 = \Sigma_0 = \Pi_0$ be the
class of formulae all of whose quantifiers are bounded. A formula is in the class
$\Sigma_{n+1}$ iff it is of the form $\exists x_1 \dots x_m \pi(x_1,\dots,x_m)$ for
$\pi \in \Pi_n$, and in $\Pi_{n+1}$ iff it is of the form
$\forall x_1 \dots x_m \sigma(x_1,\dots,x_m)$ for $\sigma \in \Sigma_n$.

\item Theories denoted $\T$, $\s$ (or $\U$) are consistent, r.e. extensions of $\pa$
(or $\IS$) in the language of arithmetic. $\T|n$ denotes the theory axiomatised by the
first $n$ axioms of $\T$.

\item $\ulcorner \phi \urcorner$ denotes the numeral for the Gödel number of $\phi$
under some fixed effective Gödel numbering, and $\ulcorner \phi(\dot{x})\urcorner$ is
the Gödel number of the sentence obtained by replacing $x$ with the value of $x$ in
$\phi(x)$.

\item Let $\prf_\T(x,y)$ be a standard proof predicate for $\T$ based on a primitive
recursive binumeration of $\T$. The symbol $:=$ denotes equality between formulas.
Let $\pr_\T(x) := \exists y \prf_\T(x,y)$, let $\bot := 0 = 1$, and let $\con_\T$ be
the $\Pi_1$-sentence $\lnot \pr_\T(\ulcorner\bot\urcorner)$.

\item Write $\gamma \subseteq \sigma$ as shorthand for
$\forall x (\gamma (x) \rightarrow \sigma(x))$ and $\gamma \equiv \sigma$ for
$\forall x (\gamma (x) \leftrightarrow \sigma(x))$.
Hence $\gamma \equiv \bot$ iff $\forall x \lnot \gamma(x)$.

\item Models of $\IS$ are denoted $\mathcal{M}$, $\mathcal{K}$ and their respective
domains $M$ and $K$. A set $A \subseteq M$ is (1) \emph{$\mathcal{M}$-definable}
if there is a formula $\phi(x,\overline{y})$
s.t.\ $A = \{ a : \mathcal{M} \vDash \phi(a,\overline{b}) \}$ with $\overline{b}$
parameters from $M$;
(2) \emph{bounded} in $\mathcal{M}$ if there is a $b \in M$ s.t.\ $a \leq b$ for
every $a \in A$;
and (3) \emph{$\mathcal{M}$-finite} (or \emph{$\mathcal{M}$-coded}) if there is a
$b \in M$ s.t.\ $A = \{ a: \mathcal{M} \models a E b \}$ where $E$ is Ackermann's
membership relation expressing ``the $a$th digit of the binary expansion of $b$ is $1$''.

\item For terms $t$, the expression $\gamma \mathrel{\equiv} t$ is short for
$\forall x (\gamma (x) \leftrightarrow x E t)$.
For a model $\mathcal{M} \vDash \ISnp$, and a set $\mathcal{M}$-definable by a
$\Sigma_{n+1}$ formula, boundedness and $\mathcal{M}$-finiteness coincide, so
$\exists t (\gamma \mathrel{\equiv} t)$ can be understood as ``$\gamma$ is bounded'',
``$\gamma$ is finite'', and ``$\gamma$ is coded''.

\item If $\mathcal{M}$ and $\mathcal{K}$ are models of $\IS$, $\mathcal{M}$ a submodel
of $\mathcal{K}$,  then $\mathcal {K}$ end-extends $\mathcal{M}$ iff for all $m \in M$
and for all $k \in K$,
\[
\mathcal{K} \models k < m \Rightarrow k \in M\text{.}
\]
\end{itemize}
\end{defn*}

\begin{fact}[The second recursion theorem; Kleene \cite{kleene1938},
see also \cite{moschovakis2010}]
If $f(z,x)$ is a partial recursive function, then there is an index $e$ such that
\[
\varphi_e(x) \simeq f(e,x)\text{.}
\]
\end{fact}

\begin{fact}[The Orey \cite{orey1961}--Hájek \cite{hajek1971}--Guaspari \cite{guaspari1979}--Lindström \cite{lindstrom1979} characterisation]
\label{thm:OHGL}
Let $\T$ and $\s$ be consistent, r.e. extensions of $\pa$ in the
language of $\pa$ expanded with a single new constant $c$.
The following are equivalent:\footnote{See also Hamkins
\protect{\cite[Lemma 2]{hamkins2026}} for a similar result.
The details for the language extension have been worked out by
Blanck and Enayat \cite[Theorem 2.10]{blanck_enayat2017} that also shows
that the equivalence of (1), (2) and (3) above remains true for
extensions of $\IS$.}
\begin{enumerate}
      \item $\s$ is $\Pi_1(c)$-conservative over $\T$;
      \item every countable model $(\mathcal{M},a)$ of $\T$ end-extends to a model $(\mathcal{K},a)$ of $\s$;
      \item for every model $(\mathcal{M},a)$ of $\T$, the theory $\s \mathrel{+} \Th_{\Sigma_1(c)}(\mathcal{M},a)$ is consistent;
      \item every model $(\mathcal{M},a)$ of $\T$ end-extends to a model $(\mathcal{K},a)$ of $\s$.
\end{enumerate}
Each of the four conditions moreover implies that:
\begin{enumerate}
\item[5.] $\s$ is interpretable in $\T$.
\end{enumerate}
For extensions of $\pa$ in the language of $\pa$, conditions (1)--(5) are all equivalent.
\end{fact}

\begin{fact}  [Overspill; e.g.~Hájek and
Pudlák \protect{\cite[IV.1.16(i)]{hajek_pudlak1993}}]
Let $a \in M$ for a non-standard $\mathcal{M} \models \ISnp$, and let
$\phi(x,y) \in \Sigma_{n+1}$.
\[
      \text{If }\mathcal{M} \models \phi(n,a) \text{ for all } n \in\omega
      \text{ then } \exists b \in M \setminus \omega \text{ s.t. }
      \mathcal{M} \models \forall x \mathop{\leq} b\, \phi(x,a)\text{.}
\]
\end{fact}

\begin{fact}[Arithmetised completeness theorem; e.g.~Hájek and
Pudlák \protect{\cite[I.4.27(1)]{hajek_pudlak1993}}]
If $\mathcal{M} \models \ISnp \mathrel{+} \con_\T$ for $\T$ a theory
$\Sigma_{n+1}$-definable in $\mathcal{M}$, then $\mathcal{M}$ end-extends to
a model of $\T$.
\end{fact}

\begin{subfacts}
\begin{fact}[Uniform essential reflection; e.g.\ Japaridze and
de Jongh \protect{\cite[p.~505]{japaridze_dejongh1998}}]
\begin{quote}
For all $\phi$ and for all $n\in\omega$,
$\T \vdash \forall x(\pr_{\T|n}(\ulcorner\phi(\dot{x})\urcorner)\rightarrow \phi(x))$.
\end{quote}
\end{fact}

\begin{fact}[Formalised small reflection;
Verbrugge and Visser \protect{\cite[Remark 4.21]{verbrugge_visser1994}}]
\begin{quote}
 $\IS \vdash \forall \phi \in \mathrm{Sent}\forall x (\pr_\T(\ulcorner\forall y \mathop{\leq} \dot{x} \prf_{\T}(\phi,y)\rightarrow \phi\urcorner))$.
\end{quote}
\end{fact}
\end{subfacts}

\section{A partial positive result}
\label{sect:positive}
For the proof of Theorem A below, we utilise an effective translation between
$\Sigma_1$ formulas and r.e.\ sets and define the desired $\gamma(x)$ through the
corresponding r.e.\ set $\W_e$ to highlight the strong affinity with a previous
construction due to Shavrukov \cite{shavrukov2012}, which is in turn related to
one of Japaridze's \cite{japaridze1994}. The salient modification is the new
component $t_x$ that keeps track of which r.e.\ set is currently being enumerated.

\begin{alpthm}
There is a $\Sigma_1$ formula $\gamma(x)$ such that
$\pa \mathrel{+} \con_\T \vdash \gamma \mathop{\equiv} \bot$, and
for all $\sigma(x) \in \Sigma_1$,
\begin{itemize}
    \item[] every model of $\T \mathrel{+} \gamma \mathop{\subseteq} \sigma \mathrel{+}
    \exists t (\gamma \mathrel{\equiv} t)$
    end-extends to a model of
    $\T \mathrel{+} \gamma \mathop{\equiv} \sigma$.\footnote{The
    statement of Theorem \ref{thm:volodya} and a proof idea were found in conversation
    with ChatGPT. See the AI declaration for details.}
\end{itemize}
\end{alpthm}

\begin{proof}
  Using the recursion theorem, define an effective sequence of triples
  $(\W_{e,  x}, r_{ x},t_x)_{x\in\omega}$ such that $\pa$ proves
\begin{align*}
  (\W_{e, 0}, r_{ 0},t_{ 0}) & = (\emptyset,\infty,\infty)\\
  (\W_{e, x+1}, r_{ x+1},t_{x+1}) & =
    \begin{cases}
(\W_{m,  x}, p, m) & \parbox[t]{5.5cm}{if, for some $p, m, y \leq x$, $p < r_{ x}$,
$\W_{e,x} \subseteq \W_{m,  x}$, and $y$ witnesses a
$\Sigma_1$ formula $\sigma(m)$ such that $p$ is a
    proof in $\T$ of $\forall t (\sigma(t) \rightarrow \W_e \mathop{\neq} \W_t)$
    (minimize on $p$ if any other tuple $(p',m',y',\sigma')$ is eligible)}\\
    (\W_{t_x,  x}, r_{ x}, t_{x}) & \parbox{5.5cm}{otherwise, if $r_{ x} \neq \infty$}\\
    (\W_{e,  x},r_{ x},t_{x}) & \parbox{5.5cm}{otherwise.}
    \end{cases}
\end{align*}
  Let $\W_e = \bigcup_x \W_{e,  x}$.

Provably in $\pa$, $\W_{e,  x+1} \supseteq \W_{e,  x}$ and $r_{ x+1} \leq r_{ x}$,
so there exists $R = \lim_x r_{ x}$.
For each stage $x$ at which the bell rings (the 1\textsuperscript{st} case applies)
we have
$r_{ x+1} < r_{ x}$, so there can be at most finitely many such $x$. Hence:
\setcounter{claim}{0}
\renewcommand{\theclaim}{A\arabic{claim}}
\begin{claim}
$\pa \vdash$ ``After a finite number of steps, $\W_e$ settles on which r.e.\ set
it enumerates.''
\end{claim}

\begin{claim}
\label{claim:Atwo}
For each $k \in \omega$, $\T \vdash R > k$.
\end{claim}
\begin{intproof}
Fix $k \in \omega$ and reason in $\T$:
\begin{quote}
\noindent Suppose $R\leq k$. Let $x$ be minimal such that $r_{ x+1} = R$.
Then
$\W_{e,  x+1} \mathop{=} \W_{m,  x}$ for some $m \leq {x}$ such that $y\leq x$
witnesses a $\Sigma_1$ formula $\sigma(m)$ such that $R$ is a proof in $\T$ of
$\forall t (\sigma(t) \rightarrow \W_e \mathop{\neq} \W_t)$.
Since $R\leq k < \infty$ is the limit rank, the bell never rings again,
and we have $\W_{e,z+1} \mathop{=} \W_{m,z}$ also for every  stage $z > x$.
It follows that $\W_e \mathop{=} \W_m$.
\end{quote}
But by small reflection,
\begin{quote}
since $\forall t (\sigma(t) \rightarrow \W_e \mathop{\neq} \W_t)$ is proved with a
proof not exceeding $k$ it must be true. But since $y$ witnesses $\sigma(m)$,
$\W_e \mathop{\neq} \W_m$ must be true.
The contradiction proves $R > k$.
\qed
\end{quote}
\end{intproof}

\noindent The proof of Claim~\ref{claim:Atwo} can be formalised in $\pa$ using
formalised small reflection.
Hence, $\pa \vdash \forall x  \pr_\T(\ulcorner R>\dot{x}\urcorner)$. Reason in $\pa$:
\begin{quote}
If the bell rings, we have $R \leq k$ for some $k$.
Since $R\leq k$ is $\pa$-equivalent to a $\Sigma_1$ sentence,
$R \leq k \rightarrow \pr_\T(\ulcorner R \leq k\urcorner)$.
But then $\pr_\T(\ulcorner k < R \leq k\urcorner)$.
\end{quote}
It follows that
$\pa \vdash \con_\T \rightarrow \text{``the bell never rings''}$.
But $\W_e$ remains empty (the final ``otherwise'' case applies) until the
bell rings and the rank drops below $\infty$, so
\begin{claim}
$\pa \mathrel{+} \con_\T \vdash \W_e \mathop{=}  \emptyset$.
\end{claim}

\begin{claim}
For each $k\in \omega$,
\[
\T \mathrel{+} \W_e \mathop{\subseteq} \W_m \mathrel{+} \exists t (W_e \mathop{\equiv} t)
\vdash \con_{\T|k}(\W_e \mathop{=} \W_m)\text{.}
\]
\end{claim}
\begin{intproof}
\noindent Fix $k \in \omega$. By uniform essential reflection, there is a $\T$-proof
$p$ of $\forall t (\pr_{\T|k}(\ulcorner \W_e \mathop{\neq} \W_{\dot{t}}\urcorner)
\rightarrow \W_e \mathop{\neq} \W_t)$.
Now fix $m \in \omega$ and argue in $\T \mathrel{+} \W_e \mathop{\subseteq} \W_m
\mathrel{+} \exists t (\W_e \mathop{\equiv} t)$:
\begin{quote}
Suppose $y$ were a proof of $\W_e \mathop{\neq} \W_m$ in $\T|k$.
Since $\W_e$ is bounded, we have $\W_{e,  x} \mathop{\subseteq} \W_{m,  x}$
for a sufficiently large $x$, that can also be chosen so that $p$, $m$ and $y$
are all below $x$.
Taking $\sigma(m)$ as
$\pr_{\T|k}(\ulcorner \W_e \mathop{\neq} \W_m\urcorner )$, which is witnessed by $y$,
the bell rings and $r_{ x+1} \leq p$.
But by Claim~\ref{claim:Atwo}, $p < R \leq r_{ x+1}$.
The contradiction proves $\con_{\T|k}(\W_e = \W_m)$.\qed
\end{quote}
\end{intproof}
The desired end-extension of $\mathcal{M}$ can now be constructed using overspill
and the Arithmetised Completeness Theorem.
\end{proof}

\section{The negative solution}
\label{sect:negative}
The main result of this note shows that the general version of Enayat's question has
a negative answer:
\begin{alpthm}
For every $\Sigma_1$-flexible formula $\gamma(x) \in \Sigma_1$,
we can effectively construct
a $\sigma(x) \in \Sigma_1$ for which there is a countable model of
$\T \mathrel{+} \gamma \mathop{\subseteq} \sigma$
with no extension to a model
of $\T \mathrel{+} \gamma \mathop{\equiv} \sigma$.\footnote{The
counterexample constructed in the proof of Theorem~\ref{thm:counterexample} was
found in conversation with ChatGPT. See the AI declaration for details.}
\end{alpthm}

\begin{proof}
Let $\gamma(x)$ be any $\Sigma_1$-flexible $\Sigma_1$ formula.
We may assume without loss of generality that $\gamma(x)$ is of the form
$\exists y \delta(x,y)$ for a $\Delta_{0}$ formula $\delta(x,y)$.
Let $\eta(x)$ be the $\Delta_0$ formula $\exists z \mathop{\leq}\, x (x = 2z)$
expressing that $x$ is even.

Define the $\Sigma_{1}$ formula $\sigma(x)$, depending on $\gamma(x)$, by
\[
\sigma(x) := x = 1 \lor (\eta(x) \land \gamma(x+2) \land \forall y \mathop{\leq} x\,  \lnot \delta(1,y))\text{.}
\]
The formula $\sigma(x)$ can be found effectively from $\gamma(x)$ and $\eta(x)$.

\setcounter{claim}{0}
\renewcommand{\theclaim}{B\arabic{claim}}
\begin{claim}\label{claim:two}
$\T \vdash \gamma \mathop{\subseteq} \sigma \land \gamma(0) \rightarrow \lnot \gamma(1)$.
\end{claim}
\begin{intproof}
Reason in $\T \mathrel{+} \gamma \mathop{\subseteq} \sigma \land  \gamma(0)$:
\begin{quote}
Take an arbitrary $z$ and instantiate $\gamma \mathop{\subseteq} \sigma$ by $x = 2z$.
Since $2z \neq 1$ and $\eta(2z)$, it follows by definition of $\sigma(x)$ that
\[
\gamma(2z) \rightarrow \gamma(2z+2) \land \forall y \mathop{\leq} 2z \,\lnot \delta(1,y)\text{.}
\]
Since $z$ is arbitrary, we have that
\begin{equation}\label{eq:ind}
\forall z (\gamma(2z) \rightarrow \gamma(2z+2) \land \forall y \mathop{\leq} 2z \,\lnot \delta(1,y)).\tag{\dag}
\end{equation}
The fact that $2z + 2 = 2(z+1)$ makes (\ref{eq:ind}) and $\gamma(0)$ imply the formula
$\gamma(0) \land \forall z (\gamma(2z) \rightarrow \gamma(2(z +1)))$, which
makes $\forall z \gamma(2z)$ follow by an application of $\Sigma_1$ induction.
Together with (\ref{eq:ind}), this implies
$\forall z \forall y \mathop{\leq} 2z \,\lnot \delta(1,y)$.
Pick any $y$, and let $z = y$. We have $y \leq 2y$, so $\lnot \delta (1,y)$.
Since $y$ was arbitrary, $\forall y \lnot \delta (1,y)$ holds, and therefore
$\lnot \gamma(1)$.
\end{quote}
Hence $\T \vdash \gamma \mathop{\subseteq} \sigma \land \gamma(0) \rightarrow \lnot \gamma(1)$.\qed
\end{intproof}

\begin{claim}
\label{claim:three}
$\T \vdash \gamma \mathop{\equiv} \sigma \rightarrow \lnot \gamma (0)$.
\end{claim}

\begin{intproof}
Note that $\T \vdash \sigma(1)$ by definition. Hence,
$\T \mathrel{+} \gamma \mathop{\equiv} \sigma \vdash \gamma(1)$, and also
$\T \mathrel{+} \gamma \mathop{\equiv} \sigma  \vdash \gamma \mathop{\subseteq} \sigma$.
By Claim~\ref{claim:two}, the conclusion follows.\qed
\end{intproof}

By flexibility of $\gamma(x)$, there is a countable model $\mathcal{M}$ of
$\T \mathrel{+} \gamma \mathop{\equiv} \eta$.
With $\sigma(x)$, $\gamma(x)$ and $\eta(x)$ as above, it follows that
$\mathcal{M} \models \gamma \mathop{\subseteq} \sigma \land \gamma(0)$.
Let $\mathcal{K} \vDash \T$ be an extension of $\mathcal{M}$.
Since the MRDP theorem is provable in $\pa$
(see, e.g., Kaye \cite[Theorem~7.8]{kaye1991} and the ensuing discussion),
it follows that $\mathcal{K}$ is a $\Delta_0$-elementary extension of $\mathcal{M}$,
and therefore $\Sigma_1$ sentences persist from $\mathcal{M}$ to $\mathcal{K}$.
With $\gamma(0)$ a $\Sigma_1$ sentence, $\mathcal{K} \models \gamma(0)$, and
Claim~\ref{claim:three} rules out that
$\mathcal{K} \models \gamma \mathop{\equiv} \sigma$.
\end{proof}

\begin{cor}
\label{cor:counterexample}
Suppose that $\T \mathrel{+} \con_\T$ is consistent.
There is no $\Sigma_1$ formula $\gamma(x)$ such that
$\pa \mathrel{+} \con_\T \vdash \gamma \mathop{\equiv} \bot$ and
for all $\sigma(x) \in \Sigma_1$,
\begin{itemize}
\item[] every model of $\T \mathrel{+} \gamma \mathop{\subseteq} \sigma$
end-extends to a model of $\T \mathrel{+} \gamma \mathop{\equiv} \sigma$.
\end{itemize}
\end{cor}

\begin{proof}
Suppose, for a contradiction, that there is a $\gamma(x)$ as in the statement of
the corollary.
Since $\T + \con_\T$ is consistent and
$\pa \mathrel{+} \con_\T \vdash \gamma \mathop{\equiv} \bot$, there is a model
$\mathcal{M} \models \T \mathrel{+} \gamma \mathop{\equiv} \bot$.
Then $\mathcal{M} \models \T \mathrel{+} \gamma \mathop{\subseteq} \sigma$,
for any $\sigma(x) \in \Sigma_1$, so $\T \mathrel{+} \gamma \mathop{\equiv} \sigma$
has a model by the assumption. But then $\gamma(x)$ is $\Sigma_1$-flexible,
so Theorem~\ref{thm:counterexample} applies. Contradiction.
\end{proof}

There is a range of partial positive results falling strictly between Woodin's
theorem and the boundary given by Theorem  \ref{thm:counterexample}:
The full statements of these results are in Appendix~\ref{app:a}.
They all escape the construction in the proof of Theorem~\ref{thm:counterexample}
in various ways:
\begin{rem}
Since the model $\mathcal{M}$ witnessing Theorem~\ref{thm:counterexample} satisfies
$\gamma \mathop{\equiv} \eta$, the extension of $\gamma$ can never be bounded,
so the construction does not block Theorem~\ref{thm:volodya}.
The  $\gamma(x)$'s of Theorems~\ref{thm:W}, \ref{thm:ES}, and \ref{thm:BE}
are not $\Sigma_1$-flexible, and already $\T \mathop {+} \gamma \mathop{\equiv} \eta$
is inconsistent since $\gamma$ is provably bounded.
\end{rem}

\begin{rem}
For a $\Sigma_2$ formula $\gamma(x)$ that is flexible for $\Sigma_1$,
witnesses for instances of $\gamma(x)$ need not persist when passing to an
end-extension. Hence, the construction in Theorem~\ref{thm:counterexample}
does not block Theorem~\ref{thm:BH}.
\end{rem}

\begin{rem}
If $\gamma$ is such that $\pa \mathrel{+} \con_\T \vdash \gamma \mathop{\equiv} \bot$,
then a non-empty extension of $\gamma$ in $\mathcal{M}$ forces $\lnot \con_\T$ to hold.
Hence, the construction does not block Theorem~\ref{thm:B}.
\end{rem}

\begin{rem}
In the model $\mathcal{M} \vDash \gamma \mathop{\equiv} \eta$ witnessing
Theorem~\ref{thm:counterexample}, $\gamma$ and $\sigma$ differ only on the element $1$.
Hence $ \mathcal{M} \models \gamma \mathop{\equiv^*} \sigma$, which means that the
construction does not contradict the conclusion of Theorem~\ref{thm:S}: $\mathcal{M}$
is already the desired (trivial) end-extension.
\end{rem}

\section{Generalisations}
\label{sect:generalisations}
Inspection of the proofs of Theorems~\ref{thm:volodya} and \ref{thm:counterexample}
reveals that they can be miniaturised to extensions of fragments of $\pa$ by using the
proof methods of Blanck and Enayat \cite[Theorem 3.1]{blanck_enayat2017} or
Blanck \cite[Lemma 7.7]{blanck2017}, as well as hierarchically generalised by the
methods of Blanck \cite{blanck2021}. For the statement of these generalisations,
recall that $\mathcal{K}$ is a $\Sigma_n$-elementary extension of $\mathcal{M}$
whenever $\mathcal{M}$ is a submodel of $\mathcal{K}$, and for all $m \in M$ and
for all $\sigma(x) \in \Sigma_n$,
\[
    \mathcal{M} \models \sigma(m) \text{ iff } \mathcal{K} \models \sigma(m)\text{.}
\]
Let $\con_{\U,\Sigma_{n+1}}$ be the formula
$\forall y \forall z (z \in \Sigma_{n+1} \land \tr_{\Sigma_{n+1}}(z) \rightarrow \lnot \prf_{\U +z}(\ulcorner\bot\urcorner,y))$.

\begin{alpthm}\label{thm:volodyagen}
Let $\U$ be a consistent, r.e.\ extension of $\ISnp$.
There is a $\Sigma_{n+1}$ formula $\gamma(x)$ such that
$\ISnp \mathrel{+} \con_{\U,\Sigma_{n+1}} \vdash \gamma \mathop{\equiv} \bot$, and
for all $\sigma(x) \in \Sigma_{n+1}$,
\begin{itemize}
    \item[] every countable model of $\U \mathrel{+} \gamma \mathop{\subseteq} \sigma \mathrel{+}
    \exists t (\gamma \mathop{\equiv} t)$
    has a $\Sigma_n$-elementary end-extension to a model of $\U \mathrel{+} \gamma \mathop{\equiv} \sigma$.
\end{itemize}
\end{alpthm}

\begin{alpthm}
\label{thm:generalisation}
Let $\U$ be a consistent, r.e.\ extension of $\ISnp$
such that $\U \mathrel{+} \con_{\U,\Sigma_{n+1}}$ is consistent.
There is no $\Sigma_{n+1}$ formula $\gamma(x)$ such that
$\ISnp \mathrel{+} \con_{\U,\Sigma_{n+1}} \vdash \gamma \mathop{\equiv} \bot$,
and for all $\sigma(x) \in \Sigma_{n+1}$,
\begin{itemize}
    \item[] every countable model of $\U \mathrel{+} \gamma \mathop{\subseteq} \sigma$
  has a $\Sigma_n$-elementary extension satisfying
  $\U \mathrel{+} \gamma \mathop{\equiv} \sigma$.
\end{itemize}
\end{alpthm}

With this in hand, these results can be further generalised to
$\Sigma_{n+1}$-definable extensions of fragments of $\pa$ along the lines
of \cite{blanck2021}.
Such an extension of Theorem~\ref{thm:generalisation} defeats any chance of a
non-trivial positive answer for some $n$ to Question 7.22 of \cite{blanck2017} as
well as the question on p.~641 of \cite{blanck2021}.

\section*{Acknowledgments}
I am indebted to Ali Enayat for introducing me to the problem back in 2013 when
we first met in Gothenburg. Most of my time as a PhD student was spent working
with him on this topic. I am grateful to Ali for feedback on an earlier version
of this manuscript. I am also grateful for discussions I have had on the topic
with Christian Bennet, Fredrik Engström, Joel David Hamkins, Graham E.~Leigh,
Zach McKenzie, Volodya Shavrukov, Albert Visser, and just about every other
logician I have met during these last few years.

\section*{Funding}
The author was supported by the Swedish Research Council (Vetenskapsrådet) under grant 2023-00868.

\section*{AI declaration}
Bewildered by the recent (September 2026) advances in applying AI to solve
mathematical problems, I was wondering how it would fare in my field, on a
problem that I am closely familiar with and able to assess a purported solution to.
I worked with ChatGPT (OpenAI, GPT-6 Pro), access to which was provided by the
University of Gothenburg, on the proofs of Theorems~\ref{thm:volodya}
and~\ref{thm:counterexample}.

ChatGPT provided the basic idea behind the proof of Theorem~\ref{thm:volodya}.
When repeatedly asked to try to establish a positive answer to the main question,
ChatGPT repeatedly stated different versions of what is essentially
Theorem~\ref{thm:volodya},
and repeatedly presented different alleged proofs for them.
These proofs are multiple pages long and convoluted. While the claim in
Theorem~\ref{thm:volodya} is indeed correct, and the kind of method presented in
the more refined alleged proofs (a Shavrukov--Japaridze-style Solovay construction)
can be used to prove it, I have not been able to verify that any of ChatGPT's alleged
proofs of Theorem~\ref{thm:volodya} actually hold water.

Following my suggestion that the complexity gaps in the other presented partial
flexibility results could provide an obstruction to a positive solution to the problem,
ChatGPT proposed the counterexample presented in the proof of
Theorem~\ref{thm:counterexample}, and provided
a correct direct proof of the special case $\T = \pa$ of what is now
Corollary~\ref{cor:counterexample} under the assumption that
$\pa \mathrel{+} \gamma \mathop{\equiv}\eta$ is consistent.
The statement of Theorem~\ref{thm:counterexample} has been subsequently strengthened.

The construction of the counterexample combines induction and witness comparison,
two staples of the field, in an unexpected, and as far as I can tell, novel, way.
I have independently verified the here presented proofs of
Theorems~\ref{thm:volodya}  and~\ref{thm:counterexample},
and take full responsibility for the mathematical claims as well as for the
final manuscript.


    \appendix
\newpage

  \section{Full statements of partial positive results}
\setcounter{thm}{0}
\label{app:a}

\begin{thm}[Woodin \protect{\cite[Theorem 6]{woodin2011}}]
  There is a $\Sigma_{1}$ formula $\gamma(x)$ such that $\pa \mathrel{+} \con_\T \vdash \gamma \mathop{\equiv} \bot$,
  $\T \vdash \exists t (\gamma \mathop{\equiv} t)$,
   and for all
  $\sigma(x) \in \Sigma_1$,
  \begin{itemize}
    \item[] every countable model
    of $\T \mathrel{+} \gamma \mathop{\subseteq} \sigma \mathrel{+} \sigma \mathop{\equiv} s$
    end-extends to a model of $\T \mathrel{+} \gamma \mathop{\equiv} s$,
  \end{itemize}
  where $s$ is a new constant symbol.
  \end{thm}

  \begin{thm}[Enayat and Shavrukov; see \protect{\cite[Theorem A+]{blanck_enayat2017}}]
  \label{thm:ES}
  There is a $\Sigma_{1}$ formula $\gamma(x)$ such that $\pa \mathrel{+} \con_\T \vdash \gamma \mathop{\equiv} \bot$,
  $\T \vdash \exists t (\gamma \mathop{\equiv} t)$,
   and for all
  $\sigma(x) \in \Sigma_1$,
  \begin{itemize}
    \item[] every model
    of $\T \mathrel{+} \gamma \mathop{\subseteq} \sigma \mathrel{+} \sigma \mathop{\equiv} s$
    end-extends to a model of $\T \mathrel{+} \gamma \mathop{\equiv} s$,
  \end{itemize}
  where $s$ is a new constant symbol.
  \end{thm}

  \begin{thm}[Blanck and Enayat \protect{\cite[Theorem A+]{blanck_enayat2017}}]
  \label{thm:BE}
  Let $\U$ be a consistent, r.e.\ extension of $\IS$. There is a $\Sigma_{1}$ formula $\gamma(x)$ such that $\IS \mathrel{+} \con_{\U} \vdash \gamma \mathop{\equiv} \bot$,
$\U \vdash \exists t (\gamma \mathop{\equiv} t)$,
 and for all
  $\sigma(x) \in \Sigma_1$,
  \begin{itemize}
    \item[] every countable model
    of $\U \mathrel{+} \gamma \mathop{\subseteq} \sigma \mathrel{+} \sigma \mathop{\equiv} s$
    end-extends to a model of $\U \mathrel{+} \gamma \mathop{\equiv} s$,
  \end{itemize}
  where $s$ is a new constant symbol.
  \end{thm}

  \begin{thm}[Blanck \protect{\cite[Theorem 7.9]{blanck2017}} and Hamkins \protect{\cite[Theorem 22]{hamkins2026}}]
  \label{thm:BH}
  \leavevmode

  \noindent There is a {$\Sigma_{2}$} formula $\gamma(x)$ such that
  $\pa \mathrel{+} \con_\T \vdash \gamma \mathop{\equiv} \bot$, and
  for all $\sigma(x) \in \Sigma_{2}$,
  \begin{itemize}
    \item[] every model of $\T$ end-extends to a model of $\T \mathrel{+} \gamma \mathop{\equiv}\sigma$.
  \end{itemize}
  \end{thm}

    \begin{thm}[\protect{Blanck and Enayat \cite[Corollary 4.3]{blanck_enayat2017}; see also \cite[Theorem 5.1]{blanck2017}}]
  \label{thm:B}
  There is a $\Sigma_{1}$ formula $\gamma(x)$ such that
  $\pa \mathrel{+} \con_\T \vdash \gamma \mathop{\equiv} \bot$ and,
  for all $\sigma(x) \in \Sigma_{1}$,
  \begin{itemize}
    \item[] every model of $\pa \mathrel{+} \con_{\T}$ end-extends to a model of  $\T \mathrel{+} \gamma \mathop{\equiv} \sigma$.
  \end{itemize}
  \end{thm}

  \begin{thm}[Shavrukov (unpublished); see \protect{\cite[Theorem 7.20]{blanck2017}} for a proof]
  \label{thm:S}
  There is a $\Sigma_{1}$ formula $\gamma(x)$ such that  $\pa \mathrel{+} \con_\T \vdash \gamma \mathop{\equiv} \bot$, and for all $\sigma(x) \in \Sigma_{1}$,
  \begin{itemize}
    \item[] every model of $\T$ end-extends to a model of $\T \mathrel{+} \gamma \mathop{\equiv^*} \sigma $,
    \end{itemize}
  where $\equiv^*$ is equality modulo finite differences.
  \end{thm}

  \setcounter{alpthm}{0}
  \begin{alpthm}
  There is
  a $\Sigma_1$ formula $\gamma(x)$ such that
  $\pa \mathrel{+} \con_\T \vdash \gamma \mathop{\equiv} \bot$, and
  for all $\sigma(x) \in \Sigma_1$,
  \begin{itemize}
    \item[] every model of $\T \mathrel{+} \gamma \mathop{\subseteq} \sigma \mathrel{+}
    \exists t (\gamma \mathop{\equiv} t)$
    end-extends to a model of $\T \mathrel{+} \gamma \mathop{\equiv} \sigma$.
    \end{itemize}
  \end{alpthm}
  \end{document}